%% file: cned_conformal_removability_rn.tex
\documentclass[11pt]{amsart}

\usepackage{amsmath,amssymb,mathtools,tikz,hyperref}
\usepackage[initials,nobysame]{amsrefs}
            
\newtheorem{theorem}{Theorem}[section]
\newtheorem{lemma}[theorem]{Lemma}
\newtheorem{corollary}[theorem]{Corollary}
\numberwithin{equation}{section}

\newcommand{\C}{\mathbb C}
\newcommand{\N}{\mathbb N}
\newcommand{\R}{\mathbb R}
\newcommand{\Z}{\mathbb Z}
\newcommand{\Mod}{\operatorname{Mod}_n}
\newcommand{\dd}{\,\mathrm d}
\newcommand{\loc}{\mathrm{loc}}
\DeclareMathOperator{\dist}{dist}
\DeclareMathOperator{\diam}{diam}

\title[CNED sets and Sobolev removability]{CNED sets and Sobolev removability}
\author{Dimitrios Ntalampekos}
\address{Department of Mathematics, Aristotle University of Thessaloniki, Thessaloniki, 54152, Greece.}
\thanks{D.~N.\ is supported by the European Union (ERC, GRComPaS, Grant Agreement no.\ 101214615). Views and opinions expressed are however those of the author only and do not necessarily reflect those of the European Union or the European Research Council. Neither the European Union nor the granting authority can be held responsible for them.}
\email{dntalam@math.auth.gr}
\date{\today}

\begin{document}
\begin{abstract}
We prove that a compact set in $\mathbb R^n$ is removable for continuous $W^{1,n}$ functions if and only if it is countably negligible for extremal distances (CNED). This gives an affirmative answer to a problem posed by the author. Assuming the results announced by OpenAI on Koebe's circle domain conjecture and the rigidity of circle domains, we obtain the following consequences in the plane. For compact sets, conformal removability, the CNED property, and removability for continuous $W^{1,2}$ functions are equivalent. Moreover, every compact conformally non-removable set contains a compact totally disconnected subset that is itself conformally non-removable. Finally, the union of two compact conformally removable sets is conformally removable, and conformal removability is a local property.
\end{abstract}
\maketitle

\section{Introduction}

In this paper we characterize removable sets for continuous Sobolev functions in terms of sets that are countably negligible for extremal distances, as introduced by the author in \cites{Ntalampekos:metric_definition, Ntalampekos:cned}. The main results of the paper are stated in Sections \ref{sec:intro:cned} and \ref{sec:intro:var}, and their proofs, given in Sections \ref{sec:distance}--\ref{sec:subsets}, are self-contained. In Sections \ref{sec:intro:conf} and \ref{sec:intro:rig}, we give
applications of these results by combining them with OpenAI's announced
solution of Koebe's circle domain conjecture~\cites{OpenAI:koebe, OpenAI:rigidity}.

\subsection{CNED sets and Sobolev removable sets}\label{sec:intro:cned}
We suppose throughout that $n\geq 2$. For disjoint non-empty compact sets $A,B\subset\R^n$, let $\Gamma(A,B)$ be the family of curves in $\R^n$ joining $A$ to $B$. For a set $E\subset \R^n$ we set
\[
    \Gamma_\sigma(A,B;E)
    =\{\gamma\in\Gamma(A,B):
       |\gamma|\cap E\text{ is at most countable}\},
\]
where $|\gamma|$ denotes the image of $\gamma$. The intersection points of $|\gamma|$ with $E$ are counted without multiplicity. A set $E\subset \R^n$ is \emph{countably negligible for extremal distances}, or \emph{CNED}, if for every pair of disjoint non-degenerate continua $A,B\subset\R^n$, we have
$$\Mod \Gamma_\sigma(A,B;E)=\Mod \Gamma(A,B).$$
That is, the conformal modulus of the family of curves joining $A$ to $B$ in $\R^n$ is unchanged when one restricts to curves that meet $E$ in at most countably many points. 

CNED sets are reminiscent of NED sets, studied by Ahlfors and Beurling \cite{AhlforsBeurling:Nullsets}. NED sets are defined similarly to CNED sets, but one requires $|\gamma|\cap E$ to be empty (except possibly at the endpoints) instead of countable. Ahlfors and Beurling proved that NED sets provide a characterization for sets that are \textit{$S$-removable} (for the Schlicht class of conformal maps); a compact set $E\subset \C$ is $S$-removable if every conformal embedding $f\colon \C\setminus E\to \C$ is the restriction of a M\"obius transformation. Moreover, NED sets are precisely the sets that are removable for the Sobolev space $W^{1,n}$ in $\R^n$ \cite{VodopjanovGoldstein:removable}; a compact set $E\subset \R^n$ is \textit{removable for the space} $W^{1,n}$ if every function in $W^{1,n}(\R^n\setminus E)$ is the restriction of a function in $W^{1,n}(\R^n)$ with equal norm.

The current author studied CNED sets in connection with removability problems related to (quasi)conformal maps and Sobolev functions. A closed set $E\subset\R^n$ is \emph{removable for continuous $W^{1,n}$ functions} if every continuous function $u\colon\R^n\to\R$ in $W^{1,n}(\R^n\setminus E)$ belongs to $W^{1,n}(\R^n)$. Every compact CNED set in $\R^n$ is removable for continuous $W^{1,n}$ functions, as shown in \cite{Ntalampekos:cned}*{Theorem 1.4}. Based on several examples studied in \cite{Ntalampekos:cned} the author proposed that the converse is also true \cite{Ntalampekos:cned}*{Problem 1.15}. As our main theorem, we provide an affirmative answer to this problem.

\begin{theorem}\label{thm:main}
Let $E\subset\R^n$ be a compact set. Then $E$ is removable for continuous
$W^{1,n}$ functions if and only if $E$ is CNED.
\end{theorem}

\subsection{A variational formula}\label{sec:intro:var}
We now state the variational formula used to prove
Theorem~\ref{thm:main}.    The conformal modulus of a family
$\Gamma$ of curves in $\R^n$ is defined as
\[
    \Mod\Gamma=\inf_\rho\int_{\R^n} \rho^n\dd \lambda_n,
\]
where the infimum is taken over all Borel functions $\rho\colon\R^n\to[0,\infty]$ satisfying $\int_\gamma\rho\dd s\ge1$ for each rectifiable curve $\gamma\in\Gamma$. Such a function is called \emph{admissible} for  $\Gamma$. 

\begin{theorem}\label{thm:variational}
Let $E\subset\R^n$ be a compact set and let $A,B\subset\R^n$ be disjoint
non-empty compact sets. Then
\begin{equation}\label{eq:variational}
    \Mod\Gamma_\sigma(A,B;E)
    =\inf_u\int_{\R^n\setminus E}|\nabla u|^n\dd \lambda_n,
\end{equation}
where the infimum is taken over all continuous functions $u\colon\R^n\to[0,1]$ such that $u|_A=0$, $u|_B=1$, and $u|_{\R^n\setminus E}\in W^{1,n}(\R^n\setminus E)$. The infimum is unchanged if $u$ is required to have compact support.
\end{theorem}

When $E=\emptyset$, \eqref{eq:variational} is the usual
modulus--capacity identity; see \cite{Hesse:capacity}*{Theorem 5.5}. For general sets $E$, the competitors $u$ are continuous across $E$, although their Dirichlet energy is measured only on $\R^n\setminus E$. It is elementary to derive Theorem \ref{thm:main} from Theorem \ref{thm:variational}. 

Theorem \ref{thm:variational} is the most technical result of the paper. It is relatively easy to show the inequality that the modulus is at most the infimum in \eqref{eq:variational}. For the reverse inequality one starts with a Borel function $\rho\colon \R^n\to [0,\infty]$, $\rho\in L^n(\R^n)$, that is admissible for $\Gamma_\sigma(A,B;E)$. The goal is to construct a continuous competitor $u$ for the infimum that lies in $W^{1,n}(\R^n\setminus E)$ and has the right boundary values at $A$ and $B$. A natural approach is to define
$$d_\rho(x,y)=\inf_\gamma \int_\gamma\rho\dd s$$
where the infimum is taken over all rectifiable curves $\gamma$ connecting $x$ and $y$ such that $|\gamma|\cap E$ is countable, and then define
$$u(x)=\inf_{y\in A} d_\rho(x,y).$$
Then $u$ has the right boundary values on $A$ and $B$, after some truncation if necessary, and one can show that it lies in $W^{1,n}(B(0,R)\setminus E)$ with $|\nabla u|\leq \rho$, where $B(0,R)$ is a large ball containing $E$. However, $u$ is not, in general, continuous. The most challenging part of the proof is to make $u$ continuous. 

The key tool is the topometric Urysohn lemma of Ben Yaacov \cite{BenYaacov:lipschitz}; see Lemma \ref{lem:separator} below. Suppose that we have an extended metric $d$ on $\R^n$ that is lower semicontinuous with respect to the Euclidean metric and $\dist_d(A,B)>1$. The topometric Urysohn lemma allows us to extract a continuous function $u\colon \R^n\to [0,1]$ with $u|_A=0$ and $u|_B=1$ such that $|u(x)-u(y)|\leq d(x,y)$ for all $x,y\in \R^n$. In order to apply this lemma to $d_\rho$ we first modify $\rho$ to ensure that $d_\rho$ is an extended metric that is lower semicontinuous with respect to the Euclidean metric; this is undertaken in Section \ref{sec:distance}. Then the proof of Theorem \ref{thm:variational} is given in Section \ref{sec:variational}.

We also study the CNED condition for a set $E$ in connection with the CNED condition for its subsets. We prove the following result as an application of Theorem \ref{thm:variational}.  

\begin{theorem}\label{thm:subsets}
Let $E\subset\R^n$ be compact, and let $A,B\subset\R^n$ be disjoint
non-empty compact sets. Then
\begin{equation}\label{eq:subsets}
    \Mod\Gamma_\sigma(A,B;E)=\inf_K\Mod\Gamma_\sigma(A,B;K),
\end{equation}
where $K$ ranges over all compact totally disconnected subsets of $E$.
\end{theorem}

In particular, if $E$ is not CNED, then it contains a compact totally disconnected subset with the same property, thus answering another question of the author \cite{Ntalampekos:cned}*{Question 1.14}.

\begin{corollary}\label{cor:cantor}
Every compact set in $\R^n$ that is not CNED contains a compact totally disconnected subset that is not CNED.
\end{corollary}

\subsection{Conformal removability in the plane}\label{sec:intro:conf}

\textit{The results of this section and the next follow by combining the results of the present paper with OpenAI's announced solution of Koebe's circle
domain conjecture~\cites{OpenAI:koebe, OpenAI:rigidity}.
The author has not independently checked the proofs in these preprints.
The corresponding Lean proofs have been independently machine-checked
\cite{Koebe:Lean-Koebe-check}, and two AI-assisted assessments report that the
formal statements capture both announced results in full
\cite{Koebe:Plectis-Koebe}.}

A compact set $E\subset\C$ is \emph{conformally removable}, or \emph{$\mathrm{CH}$-removable}, if every homeomorphism of $\C$ onto itself that is conformal on $\C\setminus E$ is an affine conformal map. OpenAI \cite{OpenAI:rigidity}*{Theorem 5.1} proved that if a totally disconnected compact set $E$ is CH-removable, then it is also removable for continuous $W^{1,2}$ functions and thus it is CNED by Theorem \ref{thm:main}. In combination with our results we obtain the following characterization.

\begin{theorem}\label{thm:equivalence}
Let $E\subset \C$ be a compact set. The following are equivalent.
\begin{enumerate}
\item\label{thm:equivalence:1} $E$ is CH-removable.
\item\label{thm:equivalence:2} $E$ is removable for continuous $W^{1,2}$ functions.
\item\label{thm:equivalence:3} $E$ is CNED.
\end{enumerate}
\end{theorem}
\begin{proof}
The equivalence of \eqref{thm:equivalence:2} and \eqref{thm:equivalence:3} follows from Theorem \ref{thm:main}. Also the implication from \eqref{thm:equivalence:2} to \eqref{thm:equivalence:1} is standard. Suppose that $E$ is CH-removable, but it is not CNED. Then by Corollary \ref{cor:cantor} there exists a compact totally disconnected set $F\subset E$ that is not CNED and thus it is not removable for continuous $W^{1,2}$ functions. However, $F$ must be CH-removable as a subset of $E$. This contradicts \cite{OpenAI:rigidity}*{Theorem 5.1}.
\end{proof}

The equivalence of \eqref{thm:equivalence:1} and \eqref{thm:equivalence:3} is proposed in \cite{Ntalampekos:cned}*{Problem 1.12}. The equivalence of \eqref{thm:equivalence:1} and \eqref{thm:equivalence:2} is proposed by Bishop in \cite{Bishop:flexiblecurves}*{Question 1} and by Jones--Smirnov in \cite{JonesSmirnov:removability}.

Moreover, we obtain a series of consequences for CH-removable sets, several of which are posed as open problems in the survey \cite{Younsi:removablesurvey}. The next result resolves a problem of Bishop \cite{Bishop:flexiblecurves}*{Question 4}.

\begin{theorem}
Every compact set $E\subset \C$ that is not CH-removable contains a compact totally disconnected subset that is not CH-removable.  
\end{theorem}

The author proved that the union of two CNED compact sets is CNED \cite{Ntalampekos:cned}*{Theorem 1.2}. Hence, the same applies to the union of CH-removable sets, resolving a problem posed by Jones--Smirnov \cite{JonesSmirnov:removability}. 

\begin{theorem}
The union of two compact CH-removable sets in the plane is CH-removable. 
\end{theorem}

Yet another consequence is the locality of removability. The notion of CNED sets is local; see \cite{Ntalampekos:cned}*{Theorem 4.1}. The same applies to the notion of removability for continuous Sobolev functions; see \cite{Ntalampekos:removabilitydetour}*{Section 1.1}. We show that the same is true for CH-removability. 

\begin{theorem}
If a compact set $E\subset \C$ is CH-removable, then for every open set $U\subset \C$, every embedding $f\colon U\to \C$ that is conformal in $U\setminus E$ is conformal in $U$. 
\end{theorem}

\begin{proof}
Let $E\subset \C$ be CH-removable, $U\subset \C$ be an open set, and $f\colon U\to \C$ be an embedding  that is conformal in $U\setminus E$. By Theorem \ref{thm:equivalence}, $E$ is CNED. By \cite{Ntalampekos:metric_definition}*{Theorem 1.3} and the fact that CNED sets have measure zero (\cite{Ntalampekos:cned}*{Lemma 2.5}), we conclude that $f$ is conformal in $U$.  
\end{proof}

One can further derive several non-removability results. It is elementary to prove that certain sets are not CNED, but it is much harder to prove the failure of conformal or Sobolev removability. A \textit{packing} $\mathcal P$ in $\C$ is a collection of pairwise disjoint connected open sets $D_i$, $i\in \N$, one of which contains the exterior of a ball. The \textit{residual set} of the packing $\mathcal P$ is the compact set  $\C\setminus \bigcup_{i=1}^\infty D_i$. 

\begin{theorem}
Let $\mathcal P=\{D_i\}_{i\in \N}$ be a packing in $\C$ such that $\partial D_i\cap \partial D_j$ is countable for $i\neq j$. Then the residual set of $\mathcal P$ is not CH-removable. 
\end{theorem} 

Indeed, it is shown in \cite{Ntalampekos:cned}*{Proposition 1.11} that such residual sets are not CNED, hence not CH-removable by Theorem \ref{thm:equivalence}. This result applies to Sierpi\'nski carpets and the Sierpi\'nski gasket, giving alternative proofs of results of the author \cites{Ntalampekos:CarpetsNonremovable, Ntalampekos:gasket}. Moreover, it implies that every image of the Sierpi\'nski gasket under a homeomorphism of the plane is not CH-removable, providing an affirmative answer to a problem posed by the author in \cite{Ntalampekos:gasket}.

\subsection{Conformal rigidity of circle domains}\label{sec:intro:rig}

We present some implications in the problem of rigidity of circle domains. A \textit{circle domain} is a connected open set in the sphere $\widehat \C$ whose complementary components are closed disks or points. By applying a M\"obius transformation we restrict to circle domains that contain $\infty$ so their complement is a compact subset of $\C$. A circle domain is \textit{conformally rigid} if every conformal map onto some other circle domain is the restriction of a M\"obius transformation.  He and Schramm \cite{HeSchramm:Rigidity} proposed two conjectures that relate CH-removability and conformal rigidity. 
\begin{enumerate}
\item\label{rigidity1} A circle domain is conformally rigid if and only if its boundary is CH-removable.
\item\label{rigidity2} A circle domain is conformally rigid if and only if every Cantor subset of its boundary is CH-removable. 
\end{enumerate}
See \cites{Younsi:RemovabilityRigidityKoebe, NtalampekosYounsi:rigidity, NtalampekosYounsi:rigidity_survey} for results related to the conjectures. 

Recently, Rajala \cite{Rajala:rigidity} disproved both conjectures by providing an example of a conformally rigid circle domain whose boundary is not CH-removable, and moreover it contains a Cantor set that is not CH-removable. However, the converse direction of both conjectures remained open. Surprisingly, the recent results of OpenAI \cite{OpenAI:rigidity} provided a proof of the converse; namely, a circle domain is conformally rigid if its whole boundary is CH-removable. We formulate a stronger version based on our results.

\begin{theorem}\label{thm:rigidity}
A circle domain is conformally rigid if every compact subset of its point boundary components is CH-removable. 
\end{theorem}

The main ingredient in OpenAI's proof is the above-mentioned result \cite{OpenAI:rigidity}*{Theorem 5.1}, which proves that if a totally disconnected compact set is CH-removable, then it is removable for continuous $W^{1,2}$-functions. Then OpenAI carries some technical non-trivial argument to obtain rigidity under the assumption that the boundary is CH-removable. We can instead derive Theorem \ref{thm:rigidity} from our characterization in Theorem \ref{thm:equivalence} (which is based on \cite{OpenAI:rigidity}*{Theorem 5.1}) and on previous results. Namely, let $\Omega$ be a circle domain such that every compact subset of the point components of $\partial \Omega$ is CH-removable. In particular, every such subset is CNED by Theorem \ref{thm:equivalence}. A result of the author \cite{Ntalampekos:rigidity_cned}*{Theorem 1.2} now immediately implies the rigidity of $\Omega$. Thus, the sufficiency part of the He--Schramm conjecture \eqref{rigidity2} is true.

\subsection*{Acknowledgments}
The author would like to thank Kai Rajala for his comments. 

\subsection*{Statement on the use of AI}

The author used ChatGPT as a mathematical assistant in developing the proofs and preparing the manuscript. In particular, discussions with ChatGPT contributed to the proofs of Theorem \ref{thm:variational} and Theorem \ref{thm:subsets}. The proofs emerged from a sustained exchange rather than from a single prompt. In particular, the discussions led to the use of Ben Yaacov’s topometric Urysohn lemma in the proof of Theorem~\ref{thm:variational}. The author proposed approaches, identified gaps in the arguments suggested by ChatGPT, and simplified and generalized those arguments. The author takes responsibility for the mathematical content and presentation of the paper.

\section{Lower semicontinuity of a singular conformal metric}\label{sec:distance}

Throughout the section, we assume that $n\geq 2$. Lebesgue measure in $\R^n$ is denoted by $\lambda_n$. For $E\subset \R^n$ and $r>0$ we set $N_r(E)=\{z\in\R^n:\dist(z,E)<r\}$. An \textit{extended metric} on $\R^n$ is an extended function $d\colon \R^n\times \R^n\to [0,\infty]$ that is symmetric, it satisfies the triangle inequality, and $d(x,y)= 0$ if and only if $x=y$. 

Let $E\subset\R^n$ be a compact set. For a Borel function $\rho\colon \R^n\to [0,\infty]$ and points $x,y\in\R^n$, define
\begin{equation}\label{eq:path}
    d_\rho(x,y)=\inf_\gamma\int_\gamma\rho\dd s,
\end{equation}
where $\gamma$ ranges over all rectifiable curves from $x$ to $y$ such that $|\gamma|\cap E$ is at most countable. Constant curves are allowed. We set $d_\rho(x,y)=\infty$ if there is no such curve of finite $\rho$-length. The triangle inequality for $d_\rho$ is obtained immediately by concatenation of two curves. We shall use the fact that if $|\gamma|\cap E$ is at most countable, then $\int_\gamma\chi_E\dd s=0$; see \cite{Ntalampekos:cned}*{Lemma 2.2 (iv)} and \cite{Federer:gmt}*{2.10.13}. However, in general we could have $d_\rho(x,y)=0$ for $x\neq y$.

We shall impose a lower bound on $\rho$ that prevents curves of bounded $\rho$-length from escaping to infinity.

\begin{lemma}\label{lem:h}
Let 
$$H(r)=\frac{1}{(e+r)\log(e+r)},\,\, r\in [0,\infty)\quad \text{and}\quad h(x)=H(|x|),\,\,\,x\in \R^n.$$
We have $\int_0^\infty H(r)\dd r=\infty$ and $h\in L^n(\R^n)$. Moreover, if $R>R_0>0$, every rectifiable curve $\gamma$ connecting $\overline B(0,R_0)$ and $\partial B(0,R)$ satisfies
$$\int_\gamma h\dd s \geq \int_{R_0}^R H(r)\dd r.$$
\end{lemma}
\begin{proof}
For $T>0$ we have
\[
    \int_0^T H(r)\dd r=\log\log(e+T)\to\infty
    \quad\text{as }T\to\infty.
\]
On the other hand, let $\omega_n=\lambda_n(B(0,1))$. By polar
integration and the inequality $r^{n-1}\le(e+r)^{n-1}$, we have
\begin{align*}
    \int_{\R^n} h(x)^n\dd\lambda_n(x)
    &=n\omega_n\int_0^\infty
      \frac{r^{n-1}\dd r}{(e+r)^n\log^n(e+r)}\\
    &\le n\omega_n\int_0^\infty
      \frac{\dd r}{(e+r)\log^n(e+r)}
     =n\omega_n\int_1^\infty\frac{\dd t}{t^n}
     =\frac{n\omega_n}{n-1}.
\end{align*}
Thus $h\in L^n(\R^n,\lambda_n)$.

For the final claim, let $\gamma\colon[0,\ell]\to\R^n$ be an arclength parametrization of the curve, oriented so that $|\gamma(0)|\le R_0$ and $|\gamma(\ell)|=R$. For $r(t)=|\gamma(t)|$, $t\in [0,\ell]$, we have
\[
    |r(t)-r(s)|\le|\gamma(t)-\gamma(s)|\le |t-s|,\quad s,t\in [0,\ell].
\]
Thus, $r$ is absolutely continuous and $r'\le1$ a.e. Since $H\ge0$, we have
\begin{align*}
    \int_\gamma h\dd s&=\int_0^\ell H(r(t))\dd t \ge \int_0^\ell H(r(t))r'(t)\dd t.
\end{align*}
Let $F(s)=\int_0^s H(t)\dd t$, $s\geq 0$. Then $(F\circ r)'=(H\circ r)r'$ a.e., so by the absolute continuity of $F\circ r$ we have
\begin{align*}
 \int_0^\ell H(r(t))r'(t)\dd t&=F(r(\ell))-F(r(0))=F(R)-F(r(0))\\
 &= \int_{r(0)}^R H(t)\dd t   \ge \int_{R_0}^R H(s)\dd s,
\end{align*}
where in the last inequality we use that $r(0)\leq R_0$ and $H\geq 0$. 
\end{proof}

We will impose a second lower bound on $\rho$ that concerns its behavior near the given compact set $E$. 

\begin{lemma}\label{lem:penalty}
For each $\varepsilon>0$ there exist a Borel function $p\colon \R^n\to [0,\infty]$ and a sequence $\{r_j\}_{j\in \N}$ decreasing to $0$ such that $p|_E=0$,
$\|p\|_{L^n(\R^n)}<\varepsilon$, and
\[
    p\ge j\quad\text{on }N_{r_j}(E)\setminus E
    \quad\text{for each }j\in\N.
\]
\end{lemma}

\begin{proof}
Since $E$ is compact, the sets $N_r(E)\setminus E$ have finite Lebesgue measure
for $0<r<1$ and decrease to the empty set as $r\to 0$. We may therefore choose a sequence of positive numbers $\{r_j\}_{j\in \N}$ so that $\lambda_n(N_{r_j}(E)\setminus E)^{1/n}<2^{-j}\varepsilon$ and $r_{j+1}<r_j$ for each $j\in \N$, and $r_j\to 0$ as $j\to\infty$. Let
\[
    p=\sum_{j=1}^\infty\chi_{N_{r_j}(E)\setminus E}.
\]
It is immediate that $\|p\|_{L^n(\R^n)}<\varepsilon$. If $z\in N_{r_j}(E)\setminus E$ for some $j\in \N$, then the first $j$ terms in the sum defining $p(z)$ are all equal to $1$. Thus, $p(z)\geq j$, as desired.
\end{proof}

We include a standard lemma based on the Loewner property of Euclidean space.

\begin{lemma}\label{lem:loewner}
Let $g\in L^n(\R^n)$ be a non-negative Borel function. Let $x\in \R^n$, $R>0$, and $F_1,F_2\subset \overline B(x,R)$ be continua that intersect $\partial B(x,R)$ and $\partial B(x,R/2)$. Then there exists a rectifiable curve $\gamma$ in $\overline B(x,R)$ connecting $F_1$ and $F_2$ with
$$\int_\gamma g\dd s\leq c(n) \|g\|_{L^n(B(x,R))}.$$
\end{lemma}
\begin{proof}
Write $B=B(x,R)$. If $F_1\cap F_2\ne\emptyset$, we may take a constant curve. Otherwise, each of $F_1$ and $F_2$ meets $\partial B(x,t)$ for every $R/2<t<R$. Hence, by \cite{Vaisala:quasiconformal}*{Theorem 10.12}, the family of curves in $\overline B$ joining $F_1$ and $F_2$ has $n$-modulus bounded below by a positive constant depending only on $n$. Applying
\cite{Ntalampekos:cned}*{Lemma 3.7(ii)} to this family and to $g\chi_{\overline B}$ gives the desired curve.
\end{proof}

Under the lower bounds on $\rho$ that are provided in Lemmas \ref{lem:h}, \ref{lem:penalty}, we now prove the lower semicontinuity of $d_\rho$ with respect to the Euclidean topology in $\R^n\times \R^n$. 

\begin{lemma}\label{lem:lsc}
Let $\rho\in L^n(\R^n)$ be a non-negative Borel function such that
$\rho\ge c \cdot h$ for some $c>0$, where $h$ is as in Lemma \ref{lem:h}. Suppose that for every
$j\in\N$ there exists $r_j>0$ such that $\rho\ge j$ on
$N_{r_j}(E)\setminus E$. Then $d_\rho\colon\R^n\times\R^n\to[0,\infty]$
is lower semicontinuous in the Euclidean topology.
\end{lemma}

\begin{proof}
Let $x,y\in \R^n$ and let $x_k\to x$ and $y_k\to y$ as $k\to\infty$. We show that
\[
    d_\rho(x,y)\le\liminf_{k\to\infty}d_\rho(x_k,y_k).
\]
The assertion is immediate if $x=y$ or if the liminf is infinite. After passing to a subsequence, we may thus assume that $x\ne y$ and $L\coloneqq \lim_{k\to\infty}d_\rho(x_k,y_k)<\infty$. For each $k\in \N$ consider a rectifiable curve $\gamma_k$ from $x_k$ to $y_k$ such that $|\gamma_k|\cap E$ is countable and $\int_{\gamma_k}\rho\dd s\to L$. Let $\varepsilon>0$. Our goal is to construct a rectifiable curve $\gamma$ connecting $x$ and $y$ such that $|\gamma|\cap E$ is countable and
\begin{align}\label{lem:lsc:goal}
\int_\gamma \rho\dd s<L+3\varepsilon.
\end{align}
Then, by the definition of $d_\rho$ we have $d_\rho(x,y)< L+3\varepsilon$. By letting $\varepsilon\to 0$ we obtain the desired inequality $d_\rho(x,y)\leq L$. 

We first describe the idea behind the construction of the curve $\gamma$. We will choose balls $B_j\subset \R^n\setminus E$, $j\in \Z$, in which the integral of $\rho^n$ is arbitrarily small such that $B_j\to x$ as $j\to-\infty$ and $B_j\to y$ as $j\to\infty$. Moreover, for fixed $j\in \Z$ the ball $B_j$ is intersected by the curves $\gamma_k$ for all sufficiently large $k\in \N$. We then construct a curve $\gamma$ from $x$ to $y$ by concatenating appropriate subcurves of $\gamma_k$ connecting $B_j$ to $B_{j+1}$, together with curves in $\overline{B_j}$ of small $\rho$-length; see Figure \ref{fig:circle-splicing}. By construction, the set $|\gamma|\cap E$ is countable. We also have to ensure that $\gamma$ is rectifiable and \eqref{lem:lsc:goal} holds. 

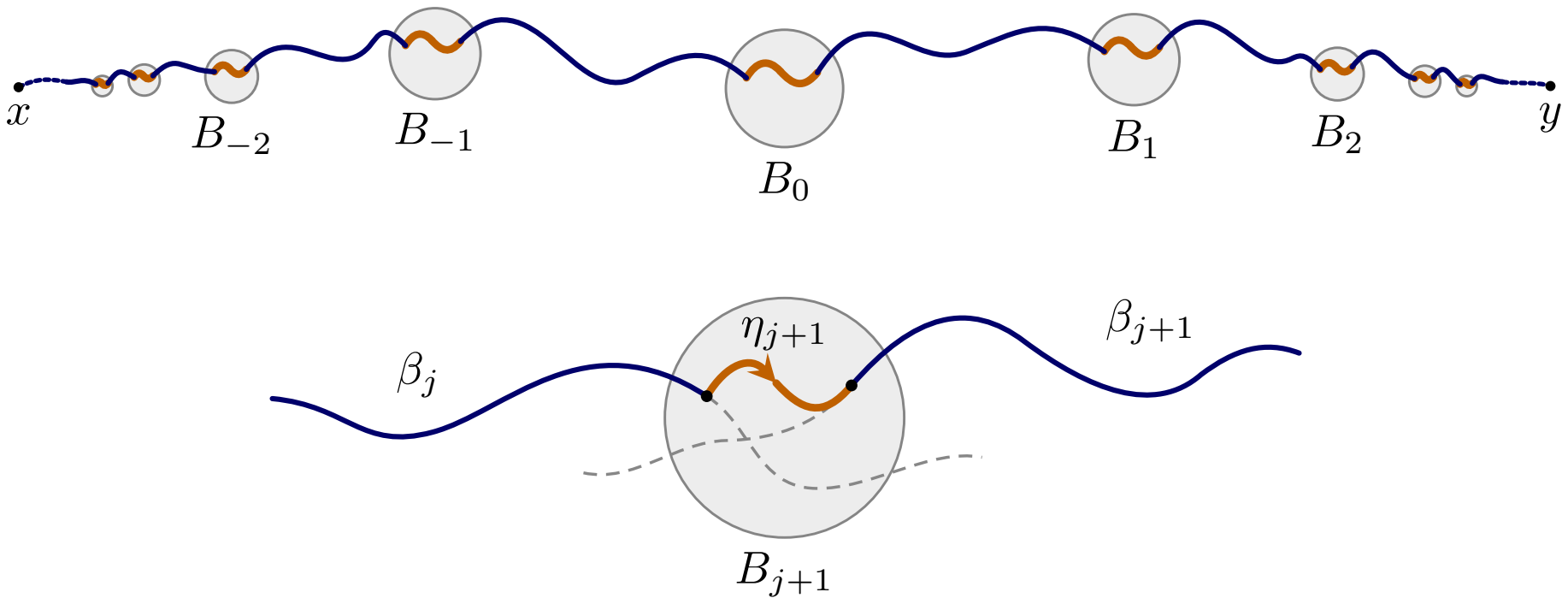
\begin{figure}
    \centering
    \input{circle_splicing.tex}
    \caption{Construction of the curve $\gamma$ from $x$ to $y$.
    The balls $B_j\subset\R^n\setminus E$ approach $x$ as
    $j\to-\infty$ and $y$ as $j\to\infty$. The lower drawing
    shows the concatenation of $\beta_{j}$, $\beta_{j+1}$ together with the curve $\eta_{j+1}$ that lies in $\overline B_{j+1}$.  The dashed continuations are not part of $\gamma$.}
    \label{fig:circle-splicing}
\end{figure}

Let $M=\sup_{k\in \N}\int_{\gamma_k}\rho\dd s$. Since the points $x_k$, $k\in \N$, lie in a fixed ball and $M<\infty$, Lemma~\ref{lem:h} and the inequality $\rho\ge c\cdot h$ imply that all the curves $\gamma_k$, $k\in \N$, lie in a fixed closed ball. On this ball $c\cdot h$ has a positive minimum, so the Euclidean lengths of the curves are uniformly bounded. For each $k\in \N$ we consider a constant speed parametrization $\gamma_k\colon [0,1]\to \R^n$ so that $\gamma_k(0)=x_k$ and $\gamma_k(1)=y_k$. By passing to a subsequence, we may assume that $\{\gamma_k\}_{k\in \N}$ converges uniformly to a curve $\alpha\colon [0,1]\to \R^n$ from $x$ to $y$. The curve $\alpha$ need not necessarily meet $E$ in at most countably many points. We claim, however, that
\begin{equation}\label{eq:no-interval}
    \text{if $\alpha([s,t])\subset E$ for some $[s,t]\subset [0,1]$, then $\alpha$ is constant on $[s,t]$.}
\end{equation}
Indeed, if $\alpha([s,t])\subset E$, then for fixed $j\in \N$ and all sufficiently large $k\in \N$, we have $\gamma_k([s,t])\subset N_{r_j}(E)$. Since $|\gamma_k|\cap E$ is countable, it follows that
\[
    \ell(\gamma_k|_{[s,t]}) =\int_{\gamma_k|_{[s,t]}}\chi_{\R^n\setminus E}\dd s
    \le \frac1j\int_{\gamma_k|_{[s,t]}}\rho\dd s
    \le \frac{M}{j}.
\]
By the lower semicontinuity of length, $\ell(\alpha|_{[s,t]})\le M/j$. Letting $j\to\infty$ proves \eqref{eq:no-interval}.

Fix an annulus $A(x;r,R)$ and consider $[s,t]\subset [0,1]$ such that $\alpha((s,t))\subset A(x;r,R)$ and $\alpha(s),\alpha(t)$ lie on distinct boundary spheres of the annulus. If $\alpha|_{[s,t]}\subset E$, then by \eqref{eq:no-interval} $\alpha$ would be constant on $[s,t]$, a contradiction. Thus, $\alpha([s,t])\setminus E\neq \emptyset$. We conclude that there exists a point $z\in \alpha([s,t])\cap A(x;r,R)$ outside $E$. Similarly, the statement applies if we replace $x$ with $y$. Hence, there exists a sequence $z_j=\alpha(t_j)\notin E\cup \{x,y\}$, $j\in \Z$, such that $0<t_j<t_{j+1}<1$ for $j\in \Z$, $z_j\to x$ as $j\to-\infty$ and $z_{j}\to y$ as $j\to\infty$. Moreover, we may have that $z_j\neq z_{k}$ for $j\neq k$. Let $j\in \Z$. Since $\rho\in L^n(\R^n)$, there exists a ball $B_j=B(z_j,r_j)\subset \overline B_j\subset \R^n\setminus E$ with $r_j<2^{-|j|}$ such that
\begin{align*}
c(n)\|\rho\|_{L^n(B_j)}<2^{-|j|-1}\varepsilon,
\end{align*}
where $c(n)$ is as in Lemma \ref{lem:loewner}. We may further require that $\overline {B_j}\cap \overline B_{k}=\emptyset$ for $k\neq j$. 

For $k\in\N$ and $j\in\Z$, let
\[
    \sigma_{k,j}=\gamma_k|_{[t_j,t_{j+1}]}
    \quad\text{and}\quad
    \ell_j=\liminf_{k\to\infty}\int_{\sigma_{k,j}}\rho\dd s.
\]
Since the intervals $[t_j,t_{j+1}]$, $j\in\Z$, have pairwise
disjoint interiors, for each $N\in\N$ we have
\[
    \sum_{|j|\le N}\ell_j
    \le \liminf_{k\to\infty}
        \sum_{|j|\le N}\int_{\sigma_{k,j}}\rho\dd s
    \le \lim_{k\to\infty}\int_{\gamma_k}\rho\dd s=L.
\]
Letting $N\to\infty$, we obtain
\begin{equation}\label{lem:lsc:lj}
    \sum_{j\in\Z}\ell_j\le L.
\end{equation}

Fix $j\in\Z$. Since $\gamma_k(t_j)\to \alpha(t_j)=z_j$ and $\gamma_k(t_{j+1})\to z_{j+1}$, we may choose $k_j\in\N$
so that $\sigma_j\coloneqq\sigma_{k_j,j}$ has initial point in
$\frac12 B_j$, terminal point in $\frac12 B_{j+1}$, and
\begin{equation}\label{lem:lsc:beta}
    \int_{\sigma_j}\rho\dd s
    <\ell_j+2^{-|j|-1}\varepsilon.
\end{equation}
Note that $\sigma_j$ and $\sigma_{j+1}$ have subcurves in $\overline B_{j+1}$ that connect $\partial B_{j+1}$ with $\partial (\frac12B_{j+1})$. By Lemma~\ref{lem:loewner}, there exists a rectifiable curve $\eta_{j+1}$ in $\overline B_{j+1}$ with endpoints on the traces of $\sigma_j$ and $\sigma_{j+1}$ such that
\begin{equation}\label{lem:lsc:loewner}
    \int_{\eta_{j+1}}\rho\dd s
    \le c(n)\|\rho\|_{L^n(B_{j+1})}
    <2^{-|j+1|-1}\varepsilon.
\end{equation}

Note that the trace of $\sigma_j$ intersects the traces of $\eta_{j},\eta_{j+1}$. Let $\beta_j$ be a subcurve of $\sigma_j$ with an endpoint on the trace of $\eta_{j}$ and an endpoint on the trace of $\eta_{j+1}$. Concatenating these curves (or appropriate subcurves) in order, we obtain a continuous map $\gamma\colon(0,1)\to\R^n$. Note that $\gamma((0,1))$ is bounded, since it consists of subarcs of the curves $\gamma_k$, $k\in \N$, and of curves inside the balls $\overline B_j$, $j\in \Z$. Since $\beta_{j}$ is a subcurve of $\sigma_j$, $j\in \Z$, by \eqref{lem:lsc:beta}, \eqref{lem:lsc:loewner}, and \eqref{lem:lsc:lj}, we have
\begin{align*}
    \int_\gamma\rho\dd s  &\le \sum_{j\in\Z}\int_{\sigma_j}\rho\dd s
        +\sum_{j\in\Z}\int_{\eta_j}\rho\dd s< \sum_{j\in\Z}\ell_j
        +\varepsilon\sum_{j\in\Z}2^{-|j|}
    \le L+3\varepsilon.
\end{align*}
Since $\rho$ is bounded from below by a positive constant on compact sets, we conclude that $\ell(\gamma)<\infty$, which implies that $\gamma$ extends to a rectifiable curve $\gamma\colon [0,1]\to \R^n$. Since $B_j\to x$ as $j\to-\infty$ and $B_j\to y$ as $j\to \infty$, we conclude that $\gamma(0)=x$ and $\gamma(1)=y$. Since the joining curves $\eta_j$, $j\in \Z$, miss the set $E$, the set $|\gamma|\cap E$ is contained in $\{x,y\}\cup\bigcup_{j\in\Z}(|\beta_{j}|\cap E)$ and is therefore at most countable. This completes the proof.
\end{proof}

\section{Continuous competitors and removability}\label{sec:variational}

We use the following compact metric form of the topometric Urysohn
lemma of Ben Yaacov \cite{BenYaacov:lipschitz}*{Theorem 1.6}. We give its proof for the convenience of the reader.

\begin{lemma}\label{lem:separator}
Let $(Y,s_0)$ be a compact metric space and let $d$ be an extended metric on $Y$ that is lower semicontinuous with respect to the product topology induced by $s_0$. Let $A,B\subset Y$ be non-empty compact sets such that $\dist_d(A,B)>1$. Then there exists a continuous function $u\colon (Y,s_0)\to[0,1]$
such that $u|_A=0$, $u|_B=1$, and
\[
    |u(x)-u(y)|\le d(x,y)
    \qquad\text{for all }x,y\in Y.
\]
\end{lemma}

The two properties of $u$ concern different metrics: continuity is
with respect to $s_0$, while the Lipschitz bound is with respect
to $d$. For instance, the function $x\mapsto\min\{1,\dist_d(x,A)\}$ has the
required boundary values and Lipschitz bound, but need not be continuous in $s_0$. We construct $u$ by modifying the distance function $x\mapsto \dist_d(x,A)$.

\begin{proof}
Replacing $d$ by $\widetilde d=\min\{d,2\}$, we may assume that $d$
is a metric. Indeed, $\widetilde d$ is a metric that is lower
semicontinuous in the product topology induced by $s_0$. Moreover,
\[
    \dist_{\widetilde d}(A,B)=\min\{\dist_d(A,B),2\}>1.
\]
Thus the hypotheses remain valid for $\widetilde d$. Since
$\widetilde d\le d$, any function satisfying the conclusion for
$\widetilde d$ also satisfies it for $d$.

Let $P=\{(r_i,\tau_i): i\in I\}$ be a set of pairs of positive real numbers; we allow the case that $P=\emptyset$. A $P$-\textit{chain} from $x$ to $y$ consists of a finite chain of points
\[
    x=z_0,z_1,\ldots,z_m=y
\]
and a choice of \textit{type} for each step from $z_{h-1}$ to $z_h$, $h\in \{1,\dots,m\}$. The allowed types are 
\begin{itemize}
\item \textit{ordinary steps} and
\item \textit{steps of type} $(r_i,\tau_i)\in P$ provided that $s_0(z_{h-1},z_h)\leq r_i$. 
\end{itemize}
Each step is assigned a \textit{cost}. The cost of an ordinary step is $d(z_{h-1},z_h)$ and the cost of a step of type $(r_i,\tau_i)$ is $\tau_i$. The {cost} of a chain is the sum of the costs of its steps. A chain with no steps has cost zero.

Suppose that $P=\{(r_1,\tau_1),\dots,(r_k,\tau_k)\}$ is a finite set as above, with $k=0$ allowed. Let $b$ be the infimum of the costs of $P$-chains from a point of $A$ to a point of $B$. Fix $\tau>0$, and for $r>0$ set $Q(r)=P\cup \{(r,\tau)\}$. We denote by $b(r)$ the infimum of costs of $Q(r)$-chains from $A$ to $B$. We claim that
\begin{equation}\label{eq:limit-chain-cost}
    \lim_{r\to0^+}b(r)=b.
\end{equation}
Since $P\subset Q(r)$, we have $b(r)\le b$. If \eqref{eq:limit-chain-cost} fails, there are $\eta>0$, a sequence $t_n\to0$, and $Q(t_n)$-chains $z_{n,0},\ldots,z_{n,m_n}$ from $A$ to $B$ of cost at most $b-\eta$.

Every non-ordinary step in the $Q(t_n)$-chain $z_{n,0},\ldots,z_{n,m_n}$ has cost at least
\[
    \tau_*=\min\{\tau,\tau_1,\ldots,\tau_k\}>0.
\]
Let $N(n)\in \N\cup \{0\}$ be the number of non-ordinary steps in the chain $z_{n,0},\ldots,z_{n,m_n}$. Thus, the cost of this chain is bounded from below by $N(n)\tau_*$. We conclude that $N(n)\tau_*\leq b-\eta$, so $N(n)$ is uniformly bounded above in $n\in \N$. Also, by the triangle inequality for the metric $d$, we may replace each consecutive string of ordinary steps in the chain $z_{n,0},\ldots,z_{n,m_n}$ by one ordinary step without increasing the cost. After these replacements, the total number $m_n$ of steps in the chain $z_{n,0},\ldots,z_{n,m_n}$ is bounded above by $2N(n)+1$. Hence, $m_n$ is uniformly bounded above. Passing to a subsequence, we may therefore assume that every chain has the same number $m$ of steps and that the type of its $h$th step is independent of $n$ for each $h\in\{1,\dots,m\}$. Here, the step associated with $(t_n,\tau)$ is regarded as one fixed type, although $t_n$ varies with $n\in \N$.

By compactness of $(Y,s_0)$, after passing to a further subsequence we may have that the sequence $\{z_{n,h}\}_{n\in \N}$ converges to some point $z_h\in Y$ in the metric $s_0$ for every $h\in \{0,\dots,m\}$. Since $A$ and $B$ are closed, $z_0\in A$ and $z_m\in B$. Thus, we obtain a chain $z_0,\dots,z_m$ from $A$ to $B$. We will now assign the type of each step, so that this becomes a $P$-chain and then we will estimate its cost. If the step from $z_{n,h-1}$ to $z_{n,h}$ is ordinary, the lower semicontinuity of $d$ gives
\[
    d(z_{h-1},z_h)
    \le \liminf_{n\to\infty}d(z_{n,h-1},z_{n,h}).
\]
In this case, we assign the step from $z_{h-1}$ to $z_h$ to be ordinary at cost $d(z_{h-1},z_h)$. If the step from $z_{n,h-1}$ to $z_{n,h}$ is of type $(r_i,\tau_i)$, then we have $s_0(z_{n,h-1}, z_{n,h})\leq r_i$. Passing to the limit gives $s_0(z_{h-1},z_h)\le r_i$. Hence, we may assign the step from $z_{h-1}$ to $z_h$ to be of type $(r_i,\tau_i)$ at cost $\tau_i$. Finally, if the step from $z_{n,h-1}$ to $z_{n,h}$ is of the new type $(t_n,\tau)$, we have $s_0(z_{n,h-1},z_{n,h})\le t_n$, so $s_0(z_{h-1},z_h)=0$. Thus $z_{h-1}=z_h$, and we may declare the type of the step from $z_{h-1}$ to $z_h$ to be ordinary at cost $0$. Therefore, with these assignments, $z_0,\dots,z_m$ is a $P$-chain from $A$ to $B$. By the above, the cost of this chain is at most the liminf of the costs of the $Q(t_n)$-chains $z_{n,0},\ldots,z_{n,m}$, hence it is at most $b-\eta$. This contradicts the definition of $b$ and proves \eqref{eq:limit-chain-cost}.

We now choose the sets $P_k=\{(r_1,\tau_1),\ldots,(r_k,\tau_k)\}$ by induction on $k\in \N\cup \{0\}$. When $k=0$, only ordinary steps are allowed in $P_0$-chains. In this case the infimum of costs of $P_0$-chains from $A$ to $B$ is $b_0=\dist_d(A,B)$ by the triangle inequality. For $k\in \N$ let $\eta_k>0$ such that
\[
    \sum_{k=1}^{\infty}\eta_k<b_0-1.
\]
Suppose that $P_{k-1}=\{(r_1,\tau_1),\ldots,(r_{k-1},\tau_{k-1})\}$ has been defined. Let $b_{k-1}$ be infimum of costs of $P_{k-1}$-chains from $A$ to $B$. We apply \eqref{eq:limit-chain-cost} with $\tau_k=2^{-k}$ and we conclude that there exists $r_k>0$ so that if $P_k=P_{k-1}\cup \{(r_k,2^{-k})\}$, the infimum of costs of $P_k$-chains from $A$ to $B$ satisfies $b_k\ge b_{k-1}-\eta_k$. Thus, for every $k\in \N$, we have
\[
    b_k\ge b_0-\sum_{i=1}^k\eta_i
        \ge b_0-\sum_{i=1}^{\infty}\eta_i>1.
\]
We set $P_\infty=\bigcup_{k=1}^\infty P_k$. A $P_\infty$-chain consists of finitely many steps, so it is a $P_k$-chain for some $k\in \N$. Thus, the cost of each $P_\infty$-chain from $A$ to $B$ is larger than $1$. We have now completed the preparation for the construction of the function $u$. 

For $x\in Y$, let $v(x)$ be the infimum of the costs of all $P_\infty$-chains from $A$ to $x$. If $x\in A$, then $v(x)=0$ since we may use a chain with no steps. If $x\in B$, then by the above we have $v(x)\geq 1$. We set $u(x)=\min\{1,v(x)\}$, which has the required boundary values $u|_A=0$ and $u|_B=1$. Let $x,y\in Y$ and consider a $P_\infty$-chain from $A$ to $x$. Appending the ordinary step from $x$ to $y$, which has cost $d(x,y)$, we obtain a $P_\infty$-chain from $A$ to $y$. This implies that
$$v(y)\leq v(x)+d(x,y).$$
Interchanging $x$ and $y$, gives $|v(x)-v(y)|\leq d(x,y)$. Thus,
\[
    |u(x)-u(y)|\le d(x,y).
\]
Likewise, if $s_0(x,y)\le r_k$ for some $k\in \N$, we may append a step of type $(r_k,\tau_k)$ in either direction, obtaining
\[
    |u(x)-u(y)|\le \tau_k=2^{-k}.
\]
This implies that $u$ is uniformly continuous with respect to $s_0$.
\end{proof}

\begin{proof}[Proof of Theorem~\ref{thm:variational}]
Let $\Omega=\R^n\setminus E$, $\Gamma_\sigma=\Gamma_\sigma(A,B;E)$, $m=\Mod\Gamma_\sigma$. Note that $m\leq \Mod \Gamma(A,B)<\infty$. We first show that the infimum on the right-hand side of~\eqref{eq:variational} is at most $m$, even if the competitors $u$ are required to have compact support.  Fix $\varepsilon>0$ and choose an admissible density $\rho_0$ for
$\Gamma_\sigma$ with 
$$\int \rho_0^n\dd \lambda_n<m+\varepsilon/2.$$
Let $h(x)=H(|x|)$ be the radial function of Lemma \ref{lem:h}. Since $h\in L^n(\R^n)$ and the function
$p$ in Lemma~\ref{lem:penalty} can be chosen to have arbitrarily
small $L^n$-norm, we may choose $0<\delta<1$ and $p$ so that the function
\[
    \rho=(1+\delta)\rho_0+\delta h+p
    \qquad\text{satisfies}\qquad
    \int \rho^n\dd \lambda_n<m+\varepsilon.
\]
By definition, the hypotheses of Lemma~\ref{lem:lsc} hold for $\rho$. Consider the extended function 
$$d_\rho(x,y)=\inf_\gamma\int_\gamma\rho\dd s$$
as in Section \ref{sec:distance}, where $\gamma$ ranges over all rectifiable curves from $x$ to $y$ such that $|\gamma|\cap E$ is countable. Note that $d_\rho$ satisfies the triangle inequality. Since $\rho\geq \delta h$, we see that $\rho$ is bounded from below by a positive constant on compact sets. This implies that $d_\rho(x,y)\neq 0$ for $x\neq y$. Therefore,  $d_\rho\colon \R^n\times \R^n\to[0,\infty]$ is an extended metric. By Lemma~\ref{lem:lsc}, $d_\rho$ is also lower semicontinuous with respect to the Euclidean topology. 

The admissibility of $\rho_0$ for $\Gamma_\sigma$ gives
\begin{equation}\label{eq:plate-distance}
    \dist_{d_\rho}(A,B)\ge 1+\delta.
\end{equation}
Consider $R_0>0$ such that $A\cup B\cup E\subset B(0,{R_0})$. Since
$\int_{R_0}^\infty H(r)\dd r=\infty$, we may choose $R>R_0$
so that $\delta\int_{R_0}^R H(r)\dd r>1+\delta$. By Lemma \ref{lem:h}, every rectifiable curve from $B$ to $\partial B(0,R)$ has $\rho$-length at least
$\delta\int_{R_0}^R H(r)\dd r>1+\delta$. Together with~\eqref{eq:plate-distance},
this gives
\[
    \dist_{d_\rho}(A\cup\partial B(0,R),B)\ge1+\delta.
\]

We apply Lemma~\ref{lem:separator} on the compact Euclidean metric
space $Y=\overline B(0,R)$, with $d=d_\rho$; here $d_\rho$ is still defined using curves in all of $\R^n$. Lemma~\ref{lem:separator} gives a continuous function $u\colon\overline B(0,R)\to[0,1]$, equal to $0$ on
$A\cup\partial B(0,R)$ and to $1$ on $B$, such that
\[
    |u(x)-u(y)|\le d_\rho(x,y)
    \qquad\text{for all }x,y\in\overline B(0,R).
\]
We extend $u$ by zero outside $\overline B(0,R)$. Since $u$ vanishes
on $\partial B(0,R)$, the extension is continuous on $\R^n$. We claim that
\begin{equation}\label{eq:seg}
    |u(x)-u(y)|\le\int_\gamma\rho\dd s
\end{equation}
for every rectifiable curve $\gamma$ from $x$ to $y$ that meets $E$
in at most countably many points. Indeed, if $x,y\in \overline B(0,R)$, this follows from the definition of $d_\rho$. If $x\in \overline B(0,R)$ and
$y\notin\overline B(0,R)$, apply the same inequality to the subcurve
from $x$ to the first point at which $\gamma$ meets $\partial B(0,R)$.
At that point $u$ has the same value as at $y$, namely zero. Finally, if $x,y\notin \overline B(0,R)$, then $u(x)=u(y)=0$ and the claim is immediate.

Inequality \eqref{eq:seg} implies that $\rho$ is an upper gradient of $u$ in $\Omega=\R^n\setminus E$. By \cite{Hajlasz:Sobolev}*{Theorem 7.13} we have $u\in W^{1,n}_\loc(\Omega)$ and $|\nabla u|\leq \rho$ a.e.\ in $\Omega$. In particular, $|\nabla u|\in L^n(\Omega)$. Since $u$ is bounded and compactly supported, we conclude that $u\in W^{1,n}(\Omega)$. Moreover,
\[
    \int_\Omega |\nabla u|^n\dd \lambda_n  \le\int \rho^n\dd \lambda_n<m+\varepsilon .
\]
Letting $\varepsilon\to0$ proves that $m\geq \inf_u\int_\Omega |\nabla u|^n \dd \lambda_n$, where the infimum is taken over all continuous compactly supported functions $u\colon\R^n\to[0,1]$ such that $u|_A=0$, $u|_B=1$, and $u|_{\R^n\setminus E}\in W^{1,n}(\Omega)$. 

Conversely, let $u\colon\R^n\to[0,1]$ be continuous, with $u|_A=0$, $u|_B=1$, and $u|_\Omega\in W^{1,n}(\Omega)$. We do not assume that $u$ has compact support. Take a Borel representative of $|\nabla u|$ in $\Omega$ and extend it by zero on $E$ to obtain a function $g$. By Fuglede's theorem \cite{Vaisala:quasiconformal}*{Theorem 28.2}, there exists a family of curves $\Gamma_0$ in $\R^n$ with $\Mod \Gamma_0=0$ such that for every rectifiable curve $\gamma$ outside $\Gamma_0$ and for every subcurve $\beta\colon [a,b]\to \Omega$ of $\gamma$ we have
\begin{equation}\label{eq:fuglede}
    |u(\beta(b))-u(\beta(a))|\le \int_\beta g\dd s.
\end{equation}

Let $\gamma\in\Gamma_\sigma\setminus \Gamma_0$ be rectifiable and parametrized by $[0,1]$. The relatively open set $\gamma^{-1}(\Omega)$ is the union of at most countably many pairwise disjoint intervals $U_i$, $i\in I$. Applying \eqref{eq:fuglede} to compact subintervals of $U_i$, we obtain
\[
    \lambda_1((u\circ\gamma)(U_i))= \diam\bigl((u\circ\gamma)(U_i)\bigr)
    \le\int_{\gamma|_{U_i}}g\dd s.
\]
for each $i\in I$. By continuity and values of $u$ on $A,B$, we have 
\begin{align*}
[0,1] \subset u(\gamma([0,1]))\subset u(|\gamma|\cap E)\cup \bigcup_{i\in I} (u\circ \gamma)(U_i)
\end{align*}
Note that $u(|\gamma|\cap E)$ is countable. By the countable subadditivity of Lebesgue measure on $\R$, we have
\begin{align*}
1\leq \sum_{i\in I}\lambda_1((u\circ\gamma)(U_i)) \leq \sum_{i\in I} \int_{\gamma|_{U_i}} g\dd s\leq \int_\gamma g\dd s.
\end{align*}
Thus, $g$ is admissible for $\Gamma_\sigma\setminus \Gamma_0$. By the subadditivity of modulus, we conclude that
\begin{align*}
m=\Mod \Gamma_\sigma = \Mod (\Gamma_\sigma\setminus \Gamma_0)\leq \int_\Omega g^n \dd \lambda_n =\int_\Omega |\nabla u|^n \dd \lambda_n.
\end{align*}
Taking the infimum over $u$ completes the proof.
\end{proof}

\begin{proof}[Proof of Theorem~\ref{thm:main}]
The implication from the CNED condition to removability for
continuous $W^{1,n}$ functions was proved in \cite{Ntalampekos:cned}*{Theorem 1.4}. For the converse, suppose that $E$ is not CNED. If $E$ has positive Lebesgue measure, non-removability follows from \cite{Ntalampekos:gasket}*{Theorem 1.3}. Thus, we assume that $E$ has measure zero. Since $E$ is not CNED, there exist disjoint non-degenerate continua $A,B\subset\R^n$ such that
\begin{align*}
    \Mod\Gamma_\sigma(A,B;E)< \Mod\Gamma(A,B).
\end{align*}
By Theorem~\ref{thm:variational}, we may choose a compactly supported continuous function $u\colon \R^n\to [0,1]$ such that $u|_A=0$, $u|_B=1$,
$u|_{\R^n\setminus E}\in W^{1,n}(\R^n\setminus E)$, and
\begin{align}\label{thm:main:contradiction}
    \int_{\R^n\setminus E}|\nabla u|^n\dd \lambda_n<\Mod\Gamma(A,B).
\end{align}
If $E$ were removable for continuous $W^{1,n}$ functions, we would have $u\in W^{1,n}(\R^n)$. By Fuglede's theorem \cite{Vaisala:quasiconformal}*{Theorem 28.2}, there exists a curve family $\Gamma_0$ with $\Mod\Gamma_0=0$ such that $ \int_\gamma |\nabla u|\dd s\geq 1$ for each $\gamma\in \Gamma(A,B)\setminus \Gamma_0$. Thus, 
$$\Mod \Gamma(A,B)=\Mod(\Gamma(A,B)\setminus \Gamma_0)\leq \int_{\R^n} |\nabla u|^n\dd \lambda_n.$$
Since $\lambda_n(E)=0$, we have
\[
    \Mod\Gamma(A,B)\le\int_{\R^n}|\nabla u|^n\dd \lambda_n
     =\int_{\R^n\setminus E}|\nabla u|^n\dd \lambda_n.
\]
which contradicts \eqref{thm:main:contradiction}.
\end{proof}

\section{Totally disconnected subsets}\label{sec:subsets}

For a compact set $F\subset\R^n$ and a function $v\in W^{1,n}(\R^n\setminus F)$ we write
\[
    D_F(v)=
    \left(\int_{\R^n\setminus F}|\nabla v|^n\dd\lambda_n\right)^{1/n}.
\]
The following lemma shows how to modify a continuous function $v\colon \R^n\to \R$ that lies in $W^{1,n}(\R^n\setminus F)$ by an arbitrarily small amount in the uniform norm so that it lies in $W^{1,n}(\R^n\setminus F')$ for a smaller exceptional set $F'\subset F$. Moreover, the original function $v$ is constant on every connected subset of the smaller set $F'$.

\begin{lemma}\label{lem:range}
Let $\delta>0$. There exist a closed totally disconnected set $H\subset\R$ and an increasing $1$-Lipschitz function $T\colon\R\to\R$ such that $T(0)=0$ and
\[
    \sup_{t\in\R}|T(t)-t|<\delta,
\]
with the following property. For a compact set $F\subset \R^n$ and $v\in C_c(\R^n)\cap W^{1,n}(\R^n\setminus F)$, let $F'=F\cap v^{-1}(H)$. Then $T\circ v \in W^{1,n}(\R^n\setminus F')$ and
\[
    D_{F'}(T\circ v)\le D_F(v).
\]
Moreover, $v$ and $T\circ v$ are constant on each connected
subset of $F'$.
\end{lemma}

\begin{figure}
\centering
\begin{tikzpicture}[x=1.20cm,y=.61cm,font=\small]
  \foreach \a/\b/\h in {0.85/1.50/.85,2.40/2.80/1.75,3.65/4.35/2.60}{
    \fill[black!6] (\a,0) rectangle (\b,\h);
    \draw[black!40,densely dotted] (\a,0)--(\a,\h) (\b,0)--(\b,\h);
  }
  \draw[->] (-.12,0)--(5.42,0) node[right] {$t$};
  \draw[->] (0,-.12)--(0,5.28);
  \draw[black!55,dashed] (0,0)--(5.0,5.0)
     node[above left,black] {$y=t$};
  \draw[line width=1pt] (0,0)--(.85,.85)--(1.50,.85)
     --(2.40,1.75)--(2.80,1.75)--(3.65,2.60)--(4.35,2.60)
     --(5.0,3.25) node[right] {$T_3(t)$};
  \foreach \a/\b/\k in {.85/1.50/1,2.40/2.80/2,3.65/4.35/3}{
    \draw[line width=1.1pt] (\a,0)--(\b,0)
      node[midway,below=2pt] {$I_{\k}$};
    \draw[fill=white] (\a,0) circle[radius=1.25pt]
                       (\b,0) circle[radius=1.25pt];
  }
  \node[below left] at (0,0) {$0$};
\end{tikzpicture}
\caption{An approximation to $T$ obtained by removing $3$ intervals:
$T_3(t)=\int_0^t\chi_{\R\setminus(I_1\cup I_2\cup I_3)}(s)\dd s$.
Each interval gives a horizontal segment. To obtain $T$ in
Lemma~\ref{lem:range}, we remove intervals with dense union and
total length less than $\delta$.}
\label{fig:range-compression}
\end{figure}
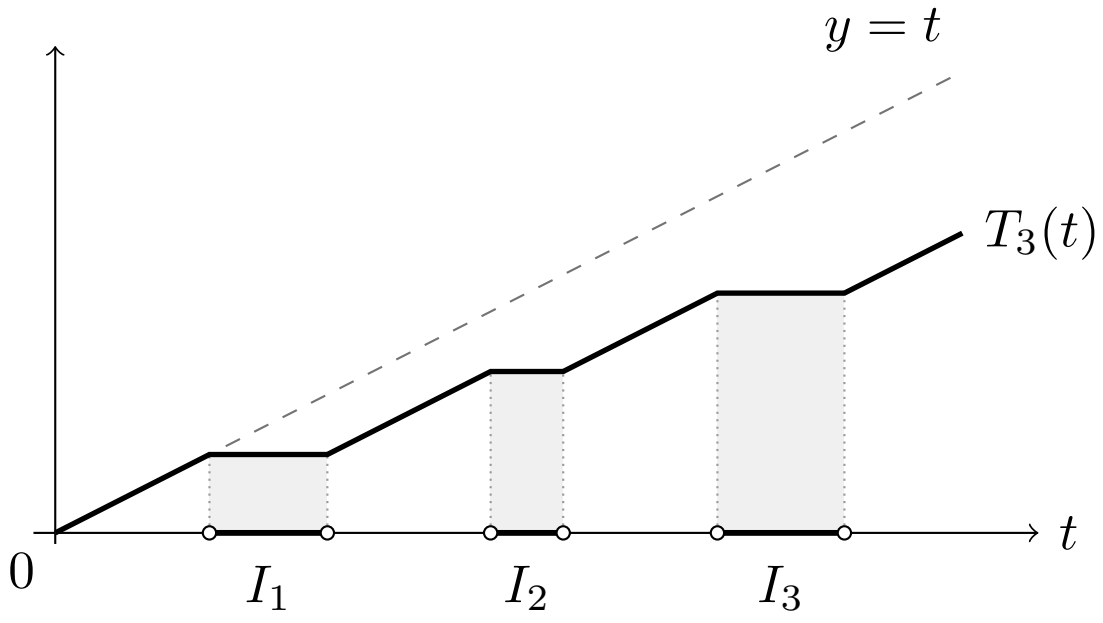

\begin{proof}
Let $O\subset\R$ be an open dense set with $\lambda_1(O)<\delta$. Set $H=\R\setminus O$ and
\[
    T(t)=\int_0^t\chi_H(s)\dd s,\qquad t\in\R.
\]
Since $O$ is dense, $H$ contains no nondegenerate interval and is
therefore totally disconnected. For $a<b$ we have
\[
    T(b)-T(a)=\lambda_1(H\cap (a,b))=(b-a)-\lambda_1(O\cap(a,b)).
\]
It follows that $T$ is increasing and $1$-Lipschitz, that
$|T(t)-t|\le\lambda_1(O)<\delta$ for each $t\in\R$, and that $T$
is constant on each component of $O$; see
Figure~\ref{fig:range-compression}.

Since $T$ is $1$-Lipschitz, on the open set $\R^n\setminus F$, the composition $T\circ v$ lies in $W^{1,n}_{\loc}(\R^n\setminus F)$ and satisfies
\[
    |\nabla(T\circ v)|\le |\nabla v|
    \quad\text{a.e.\ in }\R^n\setminus F.
\]
Observe that if $v(x)\in O$, then by continuity $v$ maps a neighborhood
of $x$ into the component of $O$ containing $v(x)$. Thus, on the open set $v^{-1}(O)$, the function $T\circ v$ is locally constant. In particular, $\nabla (T\circ v)=0$ on $v^{-1}(O)$. Since
\[
    \R^n\setminus F'=\R^n\setminus (F\cap v^{-1}(H))=(\R^n\setminus F)\cup v^{-1}(O),
\]
it follows that $T\circ v\in W^{1,n}_\loc(\R^n\setminus F')$ and
\[
    \int_{\R^n\setminus F'}|\nabla(T\circ v)|^n\dd\lambda_n =\int_{\R^n\setminus F} |\nabla (T\circ v)|^n\dd \lambda_n    \le \int_{\R^n\setminus F}|\nabla v|^n\dd\lambda_n.
\]
Since $T(0)=0$, the continuous function $T\circ v$ has compact
support, so $T\circ v\in W^{1,n}(\R^n\setminus F')$ and the desired energy bound holds.

Finally, if $C\subset F'$ is non-empty and connected, then $v(C)$
is a connected subset of $H$ and therefore consists of a single
point. Hence both $v$ and $T\circ v$ are constant on $C$.
\end{proof}

We are now ready to prove Theorem \ref{thm:subsets}. The idea of the proof is to start with a competitor $u\in C_c(\R^n)\cap W^{1,n}(\R^n\setminus E)$ for the set $E$ as in Theorem \ref{thm:variational}, and to replace it by a competitor for a compact totally disconnected set $K\subset E$ with arbitrarily small increase in energy. To do so, we first apply Lemma~\ref{lem:range} to $u$. This gives a smaller exceptional set $F_0\subset E$ and a modified function $u_0$ that is constant on each connected subset of $F_0$. We then set $v_1=u_0+\delta X_1$, where $\delta>0$ is small and $X_1$ is a smooth function of compact support that agrees with the first coordinate function $(x_1,\dots,x_n)\mapsto x_1$ near $E$. Applying the lemma to $v_1$ gives a smaller exceptional set $F_1\subset F_0$ and a modified function $u_1$. On each connected subset of $F_1$, the function $u_0$ is constant because $F_1\subset F_0$, and $v_1$ is constant by the second application of the lemma. Since $v_1-u_0=\delta x_1$ on $F_1$, the first coordinate is constant there on each connected subset. Repeating this argument for the remaining coordinates gives a compact set $K\subset E$ on each of whose connected subsets all coordinates are constant. Thus $K$ is totally disconnected. The resulting function can be made uniformly close to $u$, with arbitrarily small increase in energy.

\begin{proof}[Proof of Theorem~\ref{thm:subsets}]
Let $A,B\subset \R^n$ be disjoint non-empty compact sets. For a compact set $F\subset\R^n$, let
\[
    m(F)=\Mod\Gamma_\sigma(A,B;F).
\]
If $K\subset E$, then it is immediate that $m(E)\le m(K)$, which gives one inequality
in~\eqref{eq:subsets}.

For the reverse inequality, let $u\colon \R^n\to [0,1]$ be a compactly supported continuous function in $W^{1,n}(\R^n\setminus E)$ with $u|_A=0$ and $u|_B=1$, as in Theorem~\ref{thm:variational}. Let $\varphi\in C_c^\infty(\R^n)$ such that $\varphi=1$ in a neighborhood of $E$. For $j\in\{1,\ldots,n\}$, set
\[
    X_j(x)=\varphi(x)x_j,\qquad x=(x_1,\ldots,x_n)\in\R^n.
\]
Thus $X_j$ agrees with the $j$th coordinate function on $E$.

Fix $\delta>0$ and choose $H$ and $T$ as in Lemma~\ref{lem:range}.
We first set
\[
    F_0=E\cap u^{-1}(H),\qquad u_0=T\circ u.
\]
For $j\in\{1,\ldots,n\}$, define inductively
\[
    v_j=u_{j-1}+\delta X_j,\qquad
    F_j=F_{j-1}\cap v_j^{-1}(H),\qquad
    u_j=T\circ v_j.
\]
Each set $F_j$ is compact, and
$F_n\subset\cdots\subset F_0\subset E$.
By Lemma~\ref{lem:range}, $u_0$ is continuous with compact
support and belongs to $W^{1,n}(\R^n\setminus F_0)$. Suppose that $u_{j-1}$ is continuous with compact support and belongs to $W^{1,n}(\R^n\setminus F_{j-1})$ for some $j\in \{1,\dots,n\}$. Adding the smooth function $\delta X_j$ to $u_{j-1}$, we obtain the function $v_j$, which has the same properties. By Lemma \ref{lem:range} we see that $u_j=T\circ v_j$ is continuous with compact support
and belongs to $W^{1,n}(\R^n\setminus F_j)$.

We claim that $K\coloneqq F_n$ is totally disconnected. Let $C\subset K$ be non-empty and connected, and fix $j\in\{1,\ldots,n\}$. Since $C\subset F_{j-1}$, the function $u_{j-1}$ is constant on $C$ by Lemma~\ref{lem:range}. Since $C\subset F_j$, the same lemma shows that $v_j$ is constant on $C$. Hence $X_j=(v_j-u_{j-1})/\delta$ is constant on $C$. As $C\subset E$, this means that the $j$th coordinate is constant on $C$. This holds for every $j\in\{1,\ldots,n\}$, so $C$ is a singleton.

It remains to estimate the energy and restore the values on $A$
and $B$. The first application of Lemma~\ref{lem:range} gives
$D_{F_0}(u_0)\le D_E(u)$. For $j\in\{1,\ldots,n\}$, the lemma
and the triangle inequality in $L^n$ give
\[
    D_{F_j}(u_j)
    \le D_{F_{j-1}}(v_j)
    \le D_{F_{j-1}}(u_{j-1})
       +\delta\|\nabla X_j\|_{L^n(\R^n)}.
\]
It follows that
\[
    D_K(u_n)\le D_E(u)
       +\delta\sum_{j=1}^n\|\nabla X_j\|_{L^n(\R^n)}.
\]
Since $u_0=T\circ u$ and $\sup_{t\in\R}|T(t)-t|<\delta$, we have
$\|u_0-u\|_\infty\le\delta$ by Lemma \ref{lem:range}. For each $j\in\{1,\ldots,n\}$, recall that $v_j=u_{j-1}+\delta X_j$ and $u_j=T\circ v_j$.
Thus $\|u_j-v_j\|_\infty\le\delta$ by Lemma \ref{lem:range}. Moreover,
\[
    \|u_j-u_{j-1}\|_\infty
    \le \|u_j-v_j\|_\infty+\|v_j-u_{j-1}\|_\infty
    \le \delta+\delta\|X_j\|_\infty.
\]
Therefore,
\[
    \|u_n-u\|_\infty
    \le \|u_0-u\|_\infty
       +\sum_{j=1}^n\|u_j-u_{j-1}\|_\infty
    \le \delta\left(n+1+\sum_{j=1}^n\|X_j\|_\infty\right)
    \eqqcolon a_\delta.
\]
In particular, $u_n\le a_\delta$ on $A$ and $u_n\ge1-a_\delta$ on $B$.
For $\delta$ sufficiently small that $a_\delta<1/2$, set
\[
    w=\max\left\{0,\min\left\{1,
        \frac{u_n-a_\delta}{1-2a_\delta}\right\}\right\}.
\]
Then $w|_A=0$ and $w|_B=1$. Also, $w$ is continuous, compactly supported, and lies in $W^{1,n}(\R^n\setminus K)$ with $|\nabla w|\leq (1-2a_\delta)^{-1} |\nabla u_n|$ a.e.\ in $\R^n\setminus K$. By Theorem~\ref{thm:variational}, we obtain
\begin{align*}
    m(K)^{1/n}\le D_K(w) &\leq (1-2a_\delta)^{-1}D_K(u_n)\\
    &\le (1-2a_\delta)^{-1} \left( D_E(u)+
        \delta\sum_{j=1}^n\|\nabla X_j\|_{L^n(\R^n)} \right).
\end{align*}
Taking the infimum on the left over all compact totally disconnected sets $K\subset E$
and then letting $\delta\to0$, we obtain
\[
    \inf_K m(K)^{1/n}\le D_E(u).
\]
Taking the infimum over $u$ and applying Theorem~\ref{thm:variational} once more gives $\inf_K m(K)^{1/n}\le m(E)^{1/n}$. This completes the proof.
\end{proof}

\bibliography{../../../biblio.bib}
\end{document}

%% file: circle_splicing.tex
\begingroup
\pgfmathsetmacro{\spliceScale}{min(1,(\linewidth-1.6em)/(13cm))}%
\begin{tikzpicture}[scale=\spliceScale,
  x=1cm,y=1cm,font=\small,>=stealth,
  ball section/.style={draw=black!48,fill=black!7,line width=.55pt},
  kept/.style={draw=blue!42!black,line width=1.15pt,line cap=round},
  splice/.style={draw=orange!75!black,line width=1.65pt,line cap=round},
  unused/.style={draw=black!47,line width=.65pt,dash pattern=on 3pt off 2pt},
  tail/.style={draw=blue!42!black,line width=1pt,densely dotted,line cap=round}
]
\def\spliceFirst{(-.65,.18) .. controls (-.48,.46) and (-.28,.52) .. (-.07,.29)}
\def\spliceSecond{(-.07,.29) .. controls (.14,.06) and (.32,-.02) .. (.56,.27)}

\begin{scope}[shift={(0,1.95)}]
\coordinate (X) at (0,.03);
\coordinate (Y) at (12.8,.04);
\foreach \i/\cx/\cy/\rr in {
  1/.70/.04/.085, 2/1.05/.09/.13, 3/1.78/.12/.22,
  4/3.48/.31/.38, 5/6.40/.02/.49, 6/9.32/.26/.38,
  7/11.02/.14/.22, 8/11.75/.08/.13, 9/12.10/.04/.085}{
  \begin{scope}[shift={(\cx,\cy)},scale=\rr]
    \draw[ball section] (0,0) circle[radius=1];
    \coordinate (P\i) at (-.65,.18);
    \coordinate (Q\i) at (.56,.27);
    \draw[splice] \spliceFirst;
    \draw[splice] \spliceSecond;
  \end{scope}
}
\draw[tail] (X) .. controls (.15,.11) and (.26,.10) .. (.40,.075);
\draw[kept] (.40,.075) .. controls (.48,.06) and (.53,.12) .. (P1);
\draw[kept] (Q1) .. controls (.83,.18) and (.85,.18) .. (P2);
\draw[kept] (Q2) .. controls (1.33,.33) and (1.35,.17) .. (P3);
\draw[kept] (Q3) .. controls (2.29,.65) and (2.62,.03) .. (2.93,.37)
                 .. controls (3.01,.47) and (3.05,.57) .. (P4);
\draw[kept] (Q4) .. controls (4.30,1.03) and (4.64,-.16) .. (5.15,.11)
                 .. controls (5.52,.31) and (5.74,.40) .. (P5);
\draw[kept] (Q5) .. controls (7.13,.87) and (7.46,.14) .. (7.93,.33)
                 .. controls (8.38,.51) and (8.59,.65) .. (P6);
\draw[kept] (Q6) .. controls (10.00,.96) and (10.27,.08) .. (10.64,.27)
                 .. controls (10.72,.31) and (10.76,.30) .. (P7);
\draw[kept] (Q7) .. controls (11.38,.51) and (11.44,.15) .. (P8);
\draw[kept] (Q8) .. controls (11.92,.26) and (11.95,.12) .. (P9);
\draw[kept] (Q9) .. controls (12.22,.18) and (12.28,.08) .. (12.40,.075);
\draw[tail] (12.40,.075) .. controls (12.54,.055) and (12.67,.08) .. (Y);
\fill (X) circle[radius=1.2pt] node[below] {$x$};
\fill (Y) circle[radius=1.2pt] node[below] {$y$};
\foreach \x/\y/\lab in {1.78/-.13/-2,3.48/-.10/-1,6.40/-.51/0,9.32/-.16/1,11.02/-.12/2}
  \node[anchor=north,inner sep=2pt] at (\x,\y) {$B_{\lab}$};
\end{scope}

\begin{scope}[shift={(6.4,-.78)}]
\draw[ball section] (0,0) circle[radius=1];
\coordinate (P) at (-.65,.18);
\coordinate (Q) at (.56,.27);

\draw[unused] (P) .. controls (-.28,-.05) and (-.24,-.58) .. (.26,-.59)
                   .. controls (.73,-.60) and (1.21,-.25) .. (1.65,-.33);
\draw[unused] (-1.68,-.46) .. controls (-1.26,-.55) and (-.91,-.20) .. (-.49,-.19)
                   .. controls (-.02,-.18) and (.31,-.02) .. (Q);

\draw[kept] (-4.28,.16) .. controls (-3.64,.10) and (-3.54,-.28) .. (-2.94,-.12)
                   .. controls (-2.34,.04) and (-1.66,.84) .. (P);
\draw[kept] (Q) .. controls (1.09,.88) and (1.55,.98) .. (2.00,.64)
                 .. controls (2.55,.23) and (3.09,.02) .. (3.48,.36)
                 .. controls (3.76,.57) and (4.01,.65) .. (4.30,.54);
\draw[splice] \spliceSecond;
\draw[splice,->] \spliceFirst;
\fill (P) circle[radius=1.4pt] (Q) circle[radius=1.4pt];
\node[anchor=north,inner sep=3pt] at (0,-1) {$B_{j+1}$};
\node at (-3.06,.36) {$\beta_{j}$};
\node at (3.06,.80) {$\beta_{j+1}$};
\node at (0,0.7) {$\eta_{j+1}$};
\end{scope}
\end{tikzpicture}%
\endgroup

%% file: cned_conformal_removability_rn.bbl
\begin{bibdiv}
\begin{biblist}

\bib{AhlforsBeurling:Nullsets}{article}{
      author={Ahlfors, Lars},
      author={Beurling, Arne},
       title={Conformal invariants and function-theoretic null-sets},
        date={1950},
     journal={Acta Math.},
      volume={83},
       pages={101\ndash 129},
}

\bib{BenYaacov:lipschitz}{article}{
      author={Ben~Yaacov, Ita\"i},
       title={Lipschitz functions on topometric spaces},
        date={2013},
     journal={J. Log. Anal.},
      volume={5},
       pages={Paper 8, 21pp},
}

\bib{Bishop:flexiblecurves}{article}{
      author={Bishop, Christopher~J.},
       title={Some homeomorphisms of the sphere conformal off a curve},
        date={1994},
     journal={Ann. Acad. Sci. Fenn. Ser. A I Math.},
      volume={19},
      number={2},
       pages={323\ndash 338},
}

\bib{Koebe:Plectis-Koebe}{misc}{
      author={Cook, Will},
       title={{Koebe}'s circle-domain conjecture, family 071},
        date={2026},
  note={\href{https://wcook04.github.io/plectis-atlas/families/071.html}{Plectis
  Atlas}, accessed December 7, 2026},
}

\bib{Federer:gmt}{book}{
      author={Federer, Herbert},
       title={Geometric measure theory},
      series={Grundlehren der mathematischen Wissenschaften},
   publisher={Springer-Verlag New York Inc., New York},
        date={1969},
      volume={153},
}

\bib{Hajlasz:Sobolev}{incollection}{
      author={Haj{\l}asz, Piotr},
       title={Sobolev spaces on metric-measure spaces},
        date={2003},
   booktitle={Heat kernels and analysis on manifolds, graphs, and metric spaces
  ({P}aris, 2002)},
      series={Contemp. Math.},
      volume={338},
   publisher={Amer. Math. Soc., Providence, RI},
       pages={173\ndash 218},
}

\bib{HeSchramm:Rigidity}{article}{
      author={He, Zheng-Xu},
      author={Schramm, Oded},
       title={Rigidity of circle domains whose boundary has {$\sigma$}-finite
  linear measure},
        date={1994},
     journal={Invent. Math.},
      volume={115},
      number={2},
       pages={297\ndash 310},
}

\bib{Hesse:capacity}{article}{
      author={Hesse, Joseph},
       title={A {$p$}-extremal length and {$p$}-capacity equality},
        date={1975},
     journal={Ark. Mat.},
      volume={13},
       pages={131\ndash 144},
}

\bib{JonesSmirnov:removability}{article}{
      author={Jones, Peter~W.},
      author={Smirnov, Stanislav~K.},
       title={Removability theorems for {S}obolev functions and quasiconformal
  maps},
        date={2000},
     journal={Ark. Mat.},
      volume={38},
      number={2},
       pages={263\ndash 279},
}

\bib{Ntalampekos:gasket}{article}{
      author={Ntalampekos, Dimitrios},
       title={{Non-removability of the {S}ierpi{\'n}ski gasket}},
        date={2019},
     journal={Invent. Math.},
      volume={216},
      number={2},
       pages={519\ndash 595},
}

\bib{Ntalampekos:removabilitydetour}{article}{
      author={Ntalampekos, Dimitrios},
       title={A removability theorem for {S}obolev functions and detour sets},
        date={2020},
     journal={Math. Z.},
      volume={296},
       pages={41\ndash 72},
}

\bib{Ntalampekos:CarpetsNonremovable}{article}{
      author={Ntalampekos, Dimitrios},
       title={Non-removability of {S}ierpi{\'n}ski carpets},
        date={2021},
     journal={Indiana Univ. Math. J.},
      volume={70},
      number={3},
       pages={847\ndash 854},
}

\bib{Ntalampekos:metric_definition}{article}{
      author={Ntalampekos, Dimitrios},
       title={Metric definition of quasiconformality and exceptional sets},
        date={2023},
     journal={Math. Ann.},
      volume={389},
      number={3},
       pages={3231\ndash 3253},
}

\bib{Ntalampekos:rigidity_cned}{article}{
      author={Ntalampekos, Dimitrios},
       title={Rigidity and continuous extension for conformal maps of circle
  domains},
        date={2023},
     journal={Trans.\ Amer.\ Math.\ Soc.},
      volume={376},
      number={7},
       pages={5221\ndash 5239},
}

\bib{Ntalampekos:cned}{article}{
      author={Ntalampekos, Dimitrios},
       title={{CNED} sets: countably negligible for extremal distances},
        date={2024},
     journal={Selecta Math. (N.S.)},
      volume={30},
      number={4},
       pages={Paper No. 61, 57 pp},
}

\bib{NtalampekosYounsi:rigidity_survey}{inproceedings}{
      author={Ntalampekos, Dimitrios},
      author={Younsi, Malik},
       title={Conformal rigidity: progress and challenges},
   booktitle={Proceedings of the 2026 international congress of basic science},
        note={To appear},
}

\bib{NtalampekosYounsi:rigidity}{article}{
      author={Ntalampekos, Dimitrios},
      author={Younsi, Malik},
       title={Rigidity theorems for circle domains},
        date={2020},
     journal={Invent. Math.},
      volume={220},
      number={1},
       pages={129\ndash 183},
}

\bib{Koebe:Lean-Koebe-check}{misc}{
      author={{oai-math-revised contributors}},
       title={{Lean} comparator verification log for {KoebeCircleDomains}},
        date={2026},
  note={\href{https://github.com/mathcommunity/oai-math-revised/blob/main/checks/comparator-2026-10-26/logs/KoebeCircleDomains.log}{Verification
  log}},
}

\bib{OpenAI:koebe}{misc}{
      author={{OpenAI}},
       title={{Koebe}'s circle-domain conjecture},
        date={2026},
  note={\href{https://github.com/openai/math/blob/main/preprints/Koebes-Circle-Domain-Conjecture-September-23-2026/paper.pdf}{Preprint}},
}

\bib{OpenAI:rigidity}{misc}{
      author={{OpenAI}},
       title={Removable boundaries and rigidity of circle domains},
        date={2026},
  note={\href{https://github.com/openai/math/blob/main/preprints/Removable-Boundaries-and-Rigidity-of-Circle-Domains-September-23-2026/paper.pdf}{Preprint}},
}

\bib{Rajala:rigidity}{article}{
      author={Rajala, Kai},
       title={Rigid circle domains with non-removable boundaries},
        date={2025},
     journal={Proc. Lond. Math. Soc. (3)},
      volume={131},
      number={3},
       pages={Paper No. e70081, 18 pp},
}

\bib{Vaisala:quasiconformal}{book}{
      author={V{\"a}is{\"a}l{\"a}, Jussi},
       title={Lectures on {$n$}-dimensional quasiconformal mappings},
      series={Lecture Notes in Mathematics},
   publisher={Springer-Verlag, Berlin-New York},
        date={1971},
      volume={229},
}

\bib{VodopjanovGoldstein:removable}{article}{
      author={Vodopyanov, S.~K.},
      author={Goldshtein, V.~M.},
       title={A test of the removability of sets for {$L^{1}_{p}$} spaces of
  quasiconformal and quasi-isomorphic mappings},
        date={1977},
     journal={Sibirsk. Mat. \v{Z}.},
      volume={18},
      number={1},
       pages={48\ndash 68},
}

\bib{Younsi:removablesurvey}{article}{
      author={Younsi, Malik},
       title={On removable sets for holomorphic functions},
        date={2015},
     journal={EMS Surv. Math. Sci.},
      volume={2},
      number={2},
       pages={219\ndash 254},
}

\bib{Younsi:RemovabilityRigidityKoebe}{article}{
      author={Younsi, Malik},
       title={Removability, rigidity of circle domains and {K}oebe's
  conjecture},
        date={2016},
     journal={Adv. Math.},
      volume={303},
       pages={1300\ndash 1318},
}

\end{biblist}
\end{bibdiv}
